\documentclass[12pt,a4paper]{amsart}

\usepackage[left=25truemm,right=25truemm,top=30truemm,bottom=30truemm]{geometry}

\usepackage{mathtools}
\usepackage{amssymb}
\usepackage{thmtools}
\usepackage{mathrsfs}

\usepackage{graphicx}
\usepackage{subcaption}
\usepackage{float}
\usepackage[dvipsnames]{xcolor}
\usepackage{framed}
\usepackage[all]{xy}
\usepackage{listings}
\usepackage{setspace}
\usepackage[english]{babel}
\usepackage{amscd}

\usepackage{tikz}
\usetikzlibrary{trees}

\usepackage{hyperref}
\usepackage{cleveref}

\theoremstyle{plain}
\newtheorem{thm}{\textrm{Theorem}}[section]
\newtheorem{lem}[thm]{\textrm{Lemma}}

\theoremstyle{definition}

\newtheorem{defi}[thm]{\textrm{Definition}}
\newtheorem{rem}[thm]{\textrm{Remark}}

\title{\small Singular three-dimensional braids and their descriptions}
\author{Koki Iwakura}
\address{Joint Graduate School of Mathematics for Innovation, Kyushu University, Motooka 744, Nishi-ku, Fukuoka 819-0395, Japan}
\email{iwakura.koki0105@gmail.com}

\author{Haruchika Tsuno}
\address{Graduate School of Science, Osaka University, 1-1 Machikaneyama-cho, Toyonaka 560-0043, Japan}
\email{u916923f@ecs.osaka-u.ac.jp}

\begin{document}

\maketitle

\begin{abstract}
Singular $3$-dimensional braids are certain immersions of $3$-dimensional manifolds into $5$-dimensional manifolds whose only multiple points are transverse double points. 
They are singular analogues of the $3$-dimensional braids introduced by Carter and Kamada. 
We also introduce singular curtains base on their works, which are combinatorial objects.
Our main result establish a relationship between singular $3$-dimensional braids and singular curtains. 
These objects provide a combinatorial framework for studying generic immersions of $3$-dimensional manifolds into $S^5$. 
\end{abstract}

\section{Introduction}
In the classical theory of $1$-knots in $S^3$, braids and their transformations, namely Markov moves, play a central role; for example see~\cite{KT}. 
It is natural to ask whether a similar description exists in the next dimension. 
In this direction, surface knots, that is, surfaces embedded in $S^4$, have been studied through $2$-dimensional braids and their chart descriptions. 
Moreover, it is known that charts of equivalent $2$-dimensional braids are related by a finite sequence of chart moves.
See~\cite{Kam2, Kam3} for more details. 
Thus, $2$-dimensional braids, charts, and chart moves provide fundamental tools for the combinatorial study of surface knots.
This naturally leads to the problem of constructing analogous objects and transformations in higher dimensions.

Carter--Kamada~\cite{CK} addressed this problem by introducing $3$-dimensional braids and combinatorial objects called curtains, which describe $3$-dimensional manifolds in $S^5$. 
Their framework provides a combinatorial method for studying such higher-dimensional objects.

In this paper, we generalize $3$-dimensional braids and curtains for singular setting. 
For generic immersions of $3$-dimensional manifolds into $5$-dimensional manifolds,  the multiple points are only transverse double points.
Thus, in order to treat such immersions by similar method in \cite{CK}, we have to incorporate the data of double points into the combinatorial description.
In this paper, we generalize the notions of a $3$-dimensional braid and a curtain introduced by Carter--Kamada~\cite{CK} so that they apply to immersions with double points, and we introduce the notions of singular $3$-dimensional braids and singular curtains. 
Moreover, as the following theorems show, there is a natural correspondence between these objects.

\begin{thm}\label{mainthm: monodromy->curtain}
Let $L=L^{(1)} \sqcup L^{(2)} \subset B^3$ be an oriented link and let $q_0 \in B^3 \setminus L$.
Assume that
$$
\rho \colon \pi_1(B^3 \setminus L, q_0) \to B_d
$$
is a homomorphism such that every meridian along $L^{(1)}$ is mapped to a conjugate of a standard generator $\sigma_k$ or $\sigma_k^{-1}$ for some $k\in\{1,\dots,{d-1}\}$, and any meridian along $L^{(2)}$ is mapped to a conjugate of $\sigma_l^2$ or $\sigma_l^{-2}$ for some $l\in\{1,\dots, d-1\}$. 
Then, there exists a singular curtain $C$ such that $S(C)=L$ and $\rho_C=\rho$.
\end{thm}

\begin{thm}\label{mainthm: 3d.braid->curtain}
For any singular $3$-dimensional braid $M$ over $B^3$ of degree $d$, there exists a singular curtain $C$ of degree $d$ such that $S(C)=S(M)$ and $\rho_C=\rho_M$.
\end{thm}

We call such a description of a braid by $\rho$ a \emph{chart description}.
For the notation used in Theorems~1.1 and 1.2, see Section~2.2.

We conclude this introduction by briefly describing the organization of this paper. 
In Section~2.1, we first introduce the basic terminology and results concerning singular $2$-dimensional braids. 
In Section~2.2, we introduce the basic terminology for singular $3$-dimensional braids. 
In Section~3.1, we prove the main theorems, which are Theorems~1.1 and 1.2. 
In Section~3.2, we give the way to reconstruct singular $3$-dimensional braids from singular curtains.

Throughout this paper, all manifolds and maps are considered in the PL category. 
Moreover, we assume that all manifolds are compact and oriented, and all embeddings and immersions are locally flat. 
In this paper, we follow the terminology and notation of \cite{Kam1}.

\section{Preliminaries}
In this section, we introduce the terminology and facts to state Theorems~1.1 and 1.2 and prepare for their proofs.

\subsection{Singular braided surfaces}

In this subsection, we briefly recall the notion of singular $2$-dimensional braids and their graphical description, called the chart description; for details see \cite{Kam4,Kam5,Kam6}. 
We begin with the definition of singular braided surfaces and singular 2-dimensional braids.

Let $D^2$ be a disk and $\Sigma^2$ be an surface.
For a positive integer $d$, we fix a set $X_d$ of $d$ interior points in $D^2$. 
Let $\mathrm{pr}_1\colon D^2 \times \Sigma^2 \to D^2$ and $\mathrm{pr}_2\colon D^2 \times \Sigma^2 \to \Sigma^2$ denote the projections onto the first and second factors, respectively.

\begin{defi}
    A \emph{(simple) singular braided surface} over $\Sigma^2$ of degree $d$ is the image of an immersion $g\colon F_0 \to D^2 \times \Sigma^2$, where $F_0$ is a surface, satisfying the following conditions: 
    \begin{enumerate}
        \item All multiple points of $g$ are isolated transverse double points.
        Denote by $\widetilde{D}(g)$ the double point set in $D^2 \times \Sigma^2$, and define $D(g) = \mathrm{pr}_2(\widetilde{D}(g))$.
        \label{cd:def ssbs doublepts}
        \item For any point $p\in D(g)$, $\mathrm{pr}_2^{-1}(p)\cap \widetilde{D}(g)$ has only one point.
        \item $\mathrm{pr}_2 \circ g\colon F_0 \to \Sigma^2$ is a simple branched covering of degree $d$ whose branch value set $B(g)$ is disjoint from $D(g)$.
        \item The image of $g|_{\partial F_0}$ is a closed braid embedded in $\mathrm{Int}\,D^2 \times \partial \Sigma^2$ and satisfies equation $\mathrm{Im}(g|_{\partial F_0}) = g(F_0) \cap \partial(D^2 \times \Sigma^2)$.
        \label{cd:def ssbs boundary}
    \end{enumerate}
    In particular, 
    \begin{enumerate}
        \item[(i)] A singular braided surface over $B^2$ is called a \emph{(simple) singular $2$-dimensional braid} over $B^2$ if $\mathrm{Im}(g|_{\partial F}) = X_d \times \partial B^2$.
        \item[(ii)] A singular braided surface over $S^2$ is called a \emph{(simple) singular $2$-dimensional braid} over $S^2$.
    \end{enumerate}
\end{defi}

\begin{rem}
The non-simple singular braided surfaces can be similarly defined by the notion of non-simple branched covering maps.
\end{rem}

For a singular braided surface $F$ parameterized by $g\colon F_0\to D^2 \times \Sigma^2$, we denote
\[
    S(F) = D(g) \sqcup B(g)\subset \Sigma^2. 
\]

We introduce equivalence relations on singular $2$-dimensional braids.

\begin{defi}
    Let $F_1$ and $F_2$ be singular $2$-dimensional braids. 
    Then, they are \emph{equivalent} if there exists an isotopy $\{h_s\colon D^2 \times B^2 \to D^2 \times B^2\}_{s \in [0,1]}$ such that the following hold:
    \begin{enumerate}
        \item $h_0 = \mathrm{id}_{D^2\times B^2}$, and $h_1(F_1)=F_2$ holds.
        \item There exists an isotopy $\{\underline{h}_s\colon B^2\to B^2\}_{s\in[0,1]}$ such that the following diagram commutes:
    \[
    \begin{CD}
    D^2\times B^2 @>h_s>> D^2\times B^2 \\
    @V\mathrm{pr}_2VV @VV\mathrm{pr}_2V \\
    B^2 @>>\underline{h}_s> B^2
    \end{CD}
    \]
        \item For each $s \in [0,1]$, $h_s|_{D^2 \times \partial B^2} = \mathrm{id}_{D^2 \times \partial B^2}$.
    \end{enumerate}
    If $F_1$ and $F_2$ are equivalent via $\underline{h}_s=\mathrm{id}_{B^2}$ for every $s \in [0,1]$, then $F_1$ and $F_2$ are said to be \emph{isomorphic}.
\end{defi}

We next introduce the notion of a monodromy of singular $2$-dimensional braids.
For this purpose, we assume that the points of $X_d$ are arranged along a straight line in $D^2$.
We identify the fundamental group $\pi_1(\mathcal{C}_d, X_d)$ of the configuration space $\mathcal{C}_d$ of $D^2$ with the braid group $B_d$ of degree $d$.

Let $F$ be a singular $2$-dimensional braid over $B^2$ parameterized by $g\colon F_0 \to D^2 \times B^2$, and take a base point $q_0 \in \partial B^2$.

\begin{defi}
    A group homomorphism
    \[
    \rho_F\colon\pi_1(B^2 \setminus S(F), q_0) \to B_d
    \]
    is called the \emph{braid monodromy} of $F$ if for any loop $\alpha\colon ([0,1], \{0,1\}) \to (B^2 \setminus S(g), q_0)$, the element $\rho_F(\alpha)$ is represented by the path
    \[
    t \longmapsto \mathrm{pr}_1\bigl(F \cap \mathrm{pr}_2^{-1}(\alpha(t))\bigr).
    \]
\end{defi}

We next describe the graphical representations of singular $2$-dimensional braids and singular braided surfaces, known as chart descriptions.
In this paper, a graph may have multiple edges and loops and may also contain closed edges without vertices (called \emph{hoops}).

\begin{figure}[t]
    \begin{minipage}[b]{0.3\linewidth}
        \centering
        \includegraphics[width=0.8\linewidth]{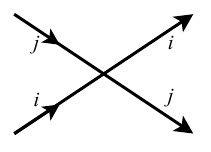}
        \subcaption{Crossing $(|i-j|\ge2)$.}
        \label{fig:cross}
    \end{minipage}
    \begin{minipage}[b]{0.3\linewidth}
        \centering
        \includegraphics[width=0.8\linewidth]{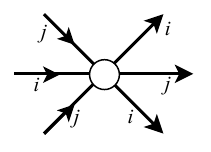}
        \subcaption{White vertex $(|i-j|=1)$.}
        \label{fig:whitevertex}
    \end{minipage}
    \caption{Chart in a neighborhood of 4- or 6-vertex.}
    \label{fig:vertices1}
\end{figure}

\begin{figure}[t]
    \begin{minipage}[b]{0.3\linewidth}
        \centering
        \includegraphics[width=0.8\linewidth]{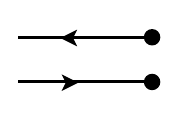}
        \subcaption{Black vertices.}
        \label{fig:blackvertex}
    \end{minipage}
    \begin{minipage}[b]{0.3\linewidth}
        \centering
        \includegraphics[width=0.8\linewidth]{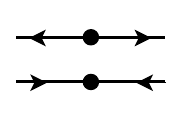}
        \subcaption{Nodes.}
        \label{fig:node}
    \end{minipage}
    \begin{minipage}[b]{0.3\linewidth}
        \centering
        \includegraphics[width=0.8\linewidth]{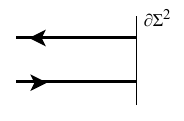}
        \subcaption{External boundary vertices.}
        \label{fig:boundarypoint}
    \end{minipage}
    \caption{Chart in a neighborhood of 1- or 2-vertex.}
    \label{fig:vertices2}
\end{figure}

\begin{defi}
    A \emph{singular chart} of degree $d$ is a graph $\Gamma \subset \Sigma^2$ with labeled and oriented edges that satisfy the following conditions.
    \begin{enumerate}
        \item $\Gamma\cap\partial \Sigma^2=\varnothing$.
        \item Each label is contained in $\{1,\dots,d-1\}$, and each vertex has valence $1,2,4$, or $6$.
        \item Around each vertex, the graph is locally described as follows.
        \begin{enumerate}
            \item At a $2$-valent vertex, the two incident edges have the same label and are both oriented either inward or outward (see Figure \ref{fig:node}).
            \item At a $4$-valent vertex, the graph is a transverse intersection of edges labeled $i$ and $j$ with $|i-j|\ge 2$ (see Figure \ref{fig:cross}). 
            \item At a $6$-valent vertex, the six incident edges are oriented so that three consecutive edges are directed toward the vertex and the other three away from it, and are labeled alternately by $i$ and $j$ with $|i-j|=1$ (See Figure \ref{fig:whitevertex}).
        \end{enumerate}
    \end{enumerate}
\end{defi}

A $1,2,4,$ or $6$-valent vertex is called a \emph{black vertex} (Figure \ref{fig:blackvertex}), a \emph{node}, a \emph{crossing}, or a \emph{white vertex}, respectively.
When $\partial \Sigma^2 \ne \varnothing$, we allow $\Gamma \cap \partial \Sigma^2 \ne \varnothing$ and call such a graph a \emph{singular chart with external boundary}.
Each point of $\Gamma \cap \partial \Sigma^2$ is regarded as a $1$-valent vertex and called an \emph{external boundary vertex} (Figure \ref{fig:boundarypoint}).

Let $\sigma_i~(i=1,\dots,d-1)$ be the standard generators of $B_d$.
Then, we have 
\[
B_d = \left\langle \sigma_1, \dots, \sigma_{d - 1} \ \middle| \
\begin{matrix}
\sigma_i\sigma_j\sigma_i = \sigma_j\sigma_i\sigma_j & (|i-j|=1),\\
\sigma_i\sigma_j = \sigma_j\sigma_i & (|i-j|>1)
\end{matrix}
\right\rangle.
\]

\begin{figure}
    \centering
    \includegraphics[width=0.4\linewidth]{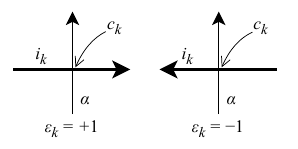}
    \caption{Local orientation of the chart and the loop, and the corresponding signature $\varepsilon_k$.}
    \label{fig:epsilonk}
\end{figure}

Let $S(\Gamma)$ denote the set of black vertices and nodes of $\Gamma$.
For a loop $\alpha: ([0,1], \{0,1\}) \to (B^2 \setminus S(\Gamma), q_0)$, assume that $\alpha$ intersects $\Gamma$ transversely.
Define the \emph{intersection word} $w(\alpha)$ by
\[
w(\alpha) = \sigma_{i_1}^{\varepsilon_1} \cdots \sigma_{i_r}^{\varepsilon_r},
\]
where $r = \#(\alpha \cap \Gamma)$, and each $\varepsilon_k \in \{\pm 1\}$ is determined by the local orientation as in Figure \ref{fig:epsilonk}.
In Figure \ref{fig:epsilonk}, the point $c_k$ denotes the $k$-th intersection point of $\alpha$ with $\Gamma$ in the order along $\alpha$, and the number $i_k$ denotes the label of the edge containing $c_k$.

Since $w(\alpha)$ is invariant under a small perturbation by homotopy in $B^2 \setminus S(\Gamma)$, the map
\[
\rho_\Gamma\colon \pi_1(B^2 \setminus S(\Gamma), q_0) \to B_d,\quad [\alpha] \mapsto w(\alpha)
\]
is a well-defined homomorphism, and is called the \emph{monodromy} of $\Gamma$.

\begin{thm}[\cite{Kam5}]
For any singular $2$-dimensional braid $F$, there exists a singular chart $\Gamma$ such that $\rho_F = \rho_\Gamma$.
\end{thm}

\begin{figure}
    \centering
    \includegraphics[width=0.8\linewidth]{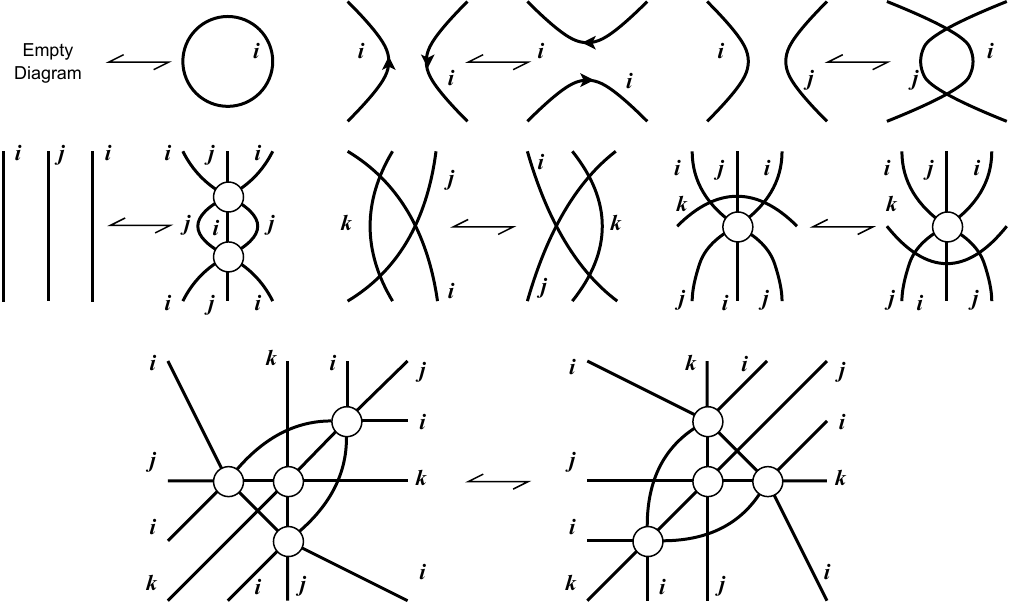}
    \caption{Chart moves away from $S(\Gamma)$.}
    \label{fig:C1moves}
\end{figure}

\begin{figure}
    \centering
    \includegraphics[width=0.8\linewidth]{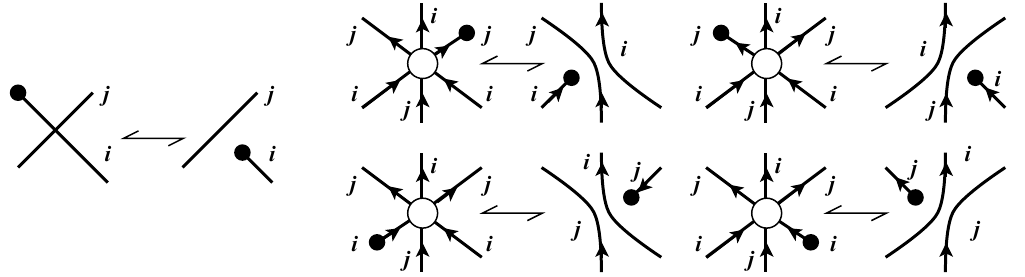}
    \caption{Chart moves that involve brack vertices.}
    \label{fig:C23moves}
\end{figure}

\begin{figure}
    \centering
    \includegraphics[width=0.8\linewidth]{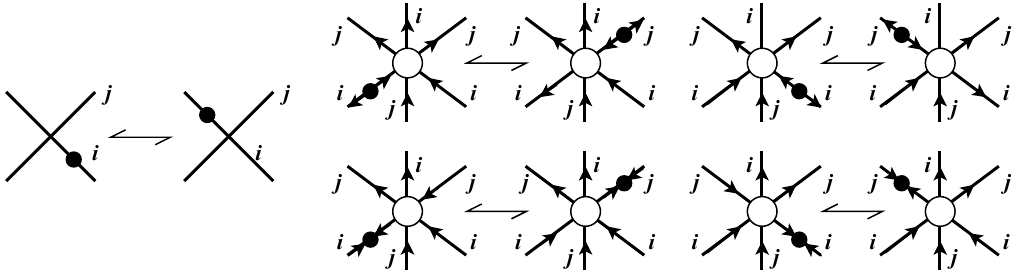}
    \caption{Chart moves that involve nodes.}
    \label{fig:C45moves}
\end{figure}

We call such a $\Gamma$ a \emph{chart description} of $F$.
The local moves in Figures \ref{fig:C1moves} -- \ref{fig:C45moves} are called \emph{chart moves}.


\begin{thm}[\cite{Kam5}, \cite{CS}, \cite{Tan}]
    Let $F$ and $F'$ be singular $2$-dimensional braids, and let $\Gamma$ and $\Gamma'$ be their chart descriptions, respectively.
    They have the following properties.
    \begin{enumerate}
        \item $F$ and $F'$ are isomorphic if and only if $S(\Gamma)=S(\Gamma')$ and $\Gamma$ can be transformed into $\Gamma'$ by a finite sequence of ambient isotopies of $B^2$ and chart moves fixing $S(\Gamma)$.
        \item $F$ and $F'$ are equivalent if and only if $\Gamma$ can be transformed into $\Gamma'$ by a finite sequence of ambient isotopies of $B^2$ and chart moves.
    \end{enumerate}
\end{thm}

\begin{rem}
    In \cite{Kam5}, chart moves are defined as five types of moves:
    CI, CII, CIII, CIV, and CV.
    The CII and CIII moves are illustrated in Figure~\ref{fig:C23moves}, where the leftmost move is CII and the others are CIII.
    Similarly, the CIV and CV moves are illustrated in Figure~\ref{fig:C45moves}, where the leftmost move is CIV and the others are CV.
    Every CI move can be realized by a finite sequence of the moves shown in Figure~\ref{fig:C1moves}.
    This result was stated in \cite{CS} and proved in \cite{Tan}. 
\end{rem}

\subsection{Singular 3-dimensional braids and singular curtains}\label{ss:3sb and scurtain}

In this subsection, we first introduce the definition of a singular $3$-dimensional braid. 
Then, we prepare the terminology needed to describe its properties and to state Theorems~\ref{mainthm: monodromy->curtain} and~\ref{mainthm: 3d.braid->curtain}.

We begin with the definition of singular $3$-dimensional braids, which is one of the main objects of this paper.

\begin{defi}
The image $M$ of an immersion $g\colon M_0 \to D^2\times B^3$, where $M_0$ is a $3$-dimensional manifold, with only transverse double points as its multiple points is called a \emph{(simple) singular $3$-dimensional braid} of degree $d$ if it satisfies the following conditions: 
\begin{enumerate}
\item The map $\mathrm{pr}_2\circ g\colon M_0\to B^3$ is a simple branched covering of degree $d$, branched along a closed $1$-dimensional submanifold $B(g)\subset B^3$.
\item The restriction $\mathrm{pr}_2|_{\widetilde{D}(g)}$ is an embedding, where $\widetilde{D}(g)$ consists of the double points of $g$. 
Moreover, $D(M)=\mathrm{pr}_2(\widetilde{D}(g))$ is disjoint from $B(g)$.
\item $g|_{\partial M_0}$ is an embedding and $\mathrm{Im}(g|_{\partial M_0})=X_d\times \partial B^3$. 
\end{enumerate}
\end{defi}

%
As in the two-dimensional case, we additionally introduce some notations.
For a singular $3$-dimensional braid $M$ parameterized by an immersion $g\colon M_0\to D^2\times B^3$, 
we set
$$
S(M)=D(g)\sqcup B(g).
$$
This is a closed $1$-dimensional submanifold of $B^3$. 

We introduce an equivalence relation for singular $3$-dimensional braids.

\begin{defi}
Let $M_1$ and $M_2$ be singular $3$-dimensional braids parameterized by $g_1\colon M_0\to D^2\times B^3$ and $g_2\colon M_0\to D^2\times B^3$. 
We say that $g_1$ and $g_2$ are \emph{equivalent} if there exists an isotopy $\{h_s\colon D^2\times B^3\to D^2\times B^3\}_{s\in[0,1]}$ such that the following hold:
\begin{enumerate}
\item $h_0=\mathrm{id}_{D^2\times B^3}$ and $h_1(M_1)=M_2$.
\item There exists an isotopy $\{\underline{h}_s\colon B^3\to B^3\}_{s\in[0,1]}$ that makes the following diagram commutative:
\[
\begin{CD}
D^2\times B^3 @>h_s>> D^2\times B^3 \\
@V\mathrm{pr}_2VV @VV\mathrm{pr}_2V \\
B^3 @>>\underline{h}_s> B^3
\end{CD}
\]
\item For every $s\in[0,1]$, we have $h_s|_{D^2\times \partial B^3}=\mathrm{id}_{D^2\times \partial B^3}$.
\end{enumerate}
In particular, if $\underline{h}_s=\mathrm{id}_{B^3}$ for every $s\in[0,1]$, then $g_1$ and $g_2$ are said to be \emph{isomorphic}.
\end{defi}

%
It is clear that both are equivalence relations.
The following facts follow immediately from the definition. 
If $g_1$ and $g_2$ are equivalent, then $S(g_1)$ and $S(g_2)$ are ambient isotopic as links in $B^3$. 
In addition, if $g_1$ and $g_2$ are isomorphic, then $S(g_1)=S(g_2)$.

We define the braid monodromy of a singular $3$-dimensional braid.

\begin{defi}
Let $M$ be a singular $3$-dimensional braid parameterized by $g\colon M_0\to D^2\times B^3$ . 
The \emph{braid monodromy} of $g$ is the homomorphism
$$
\rho_M\colon \pi_1(B^3\setminus S(M),q_0)\to B_d,\qquad
[\alpha]\mapsto [t\mapsto \mathrm{pr}_1(\mathrm{Im}\,g\cap \mathrm{pr}_2^{-1}(\alpha(t)))].
$$
Here, $B_d$ is the braid group and $q_0\in \partial B^3$.
\end{defi}


We also introduce an equivalence relation on braid monodromies associated with singular $3$-dimensional braids. 
Let $\rho_{M_1}$ and $\rho_{M_2}$ be the braid monodromies associated with singular $3$-dimensional braids $M_1$ and $M_2$, respectively. 
We say that $\rho_{M_1}$ and $\rho_{M_2}$ are \emph{equivalent} if there exists a homeomorphism $h\colon (B^3,S(M_1))\to (B^3,S(M_2))$ such that $\rho_{M_1}=\rho_{M_2}\circ h_*$.
Here,
$$
h_*\colon \pi_1(B^3\setminus S(M_1), q_0)\to \pi_1(B^3\setminus S(M_2), q_0)
$$
is the isomorphism induced by $h$. 
%

With these preparations, we state two basic properties of braid monodromy. 
%

\begin{lem}
Let $M_1$ and $M_2$ are singular $3$-dimensional braids, respectively.
\begin{enumerate}
\item If $M_1$ and $M_2$ are equivalent, then $\rho_{M_1}$ and $\rho_{M_2}$ are equivalent.
\item If $M_1$ and $M_2$ are isomorphic, then $\rho_{M_1}=\rho_{M_2}$.
\end{enumerate}
\end{lem}

\proof
Suppose that $M_1$ and $M_2$ are parameterized by $g_1$ and $g_2$, respectively. 
We set $h=\underline{h}_1$. 
Then, we obtain $h(B(g_1))=B(g_2)$ and  $h(D(g_1))=D(g_2)$. 
Thus, $h(S(M_1))=S(M_2)$, and $h_*$ holds $\rho_{M_1}=h_*\circ \rho_{M_2}$. 
\qed

\begin{lem}
Let $M$ be a singular $3$-dimensional braid parameterized by  $g\colon M_0\to D^2\times B^3$. 
Then, for any meridian element $m\in\pi_1(B^3\setminus S(M),q_0)$ with a base point $q_0\in\partial B^3$, $\rho_M(m)$ is conjugate of $\sigma_k^{\pm 1}$ if $m$ is a meridian around $B(g)$, and $\rho_M(m)$ is conjugate of $\sigma_k^{\pm2}$ if $m$ is a meridian around $D(g)$.
\end{lem}

\proof
For branched points, the statement follows from \cite{CK}. 
For double points, that follows from a similar argument in \cite{CK} as follows.
Let $\Delta$ be a meridian disk of the link $D(g)$ in $B^3$ such that $m$ is represented by $\beta^{-1} \cdot \partial \Delta \cdot \beta$, 
where $\beta$ is a path from $q_0$ to a point of $\partial \Delta$ in $B^3 \setminus S(M)$. 
The preimage $(\mathrm{pr}_2|_{M})^{-1}(\Delta)$ is a union of $d$ $2$-disks in $M$.
One pair of these disks has a double point, and the other pairs have no double points. 
The boundary $\partial \Delta_0 \cup\partial \Delta_1$ is a $(2, 2)$-torus link in the solid torus $D^2\times\partial\Delta = \mathrm{pr}^{-1}_2 (\partial\Delta)$, 
and $\rho_M(m)$ is a conjugate of a square of standard generator of $\sigma_k^2$ or $\sigma_k^{-2}$. 
\qed

We next introduce singular curtains, which play a central role in this paper. 
%
%
We identify $B^3$ with $B^2\times[0,1]$. 
For a subset $C\subset B^3$, a one-parameter family $\{C_t\}_{t\in[0,1]}$ of subsets of $B^2$ is called a \emph{motion picture} of $C$ if $C\cap (B^2\times\{t\})=C_t\times\{t\}$ for every $t\in[0,1]$.

\begin{figure}
    \begin{minipage}[b]{0.45\linewidth}
        \centering
        \includegraphics[width=1\linewidth]{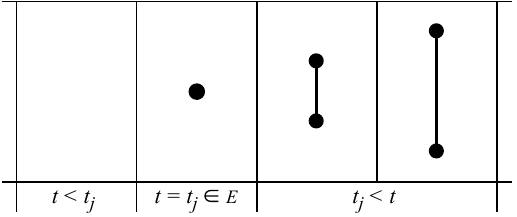}
        \subcaption{Insertion of a free edge}
        \label{fig:insFE}
    \end{minipage}
    \begin{minipage}[b]{0.45\linewidth}
        \centering
        \includegraphics[width=1\linewidth]{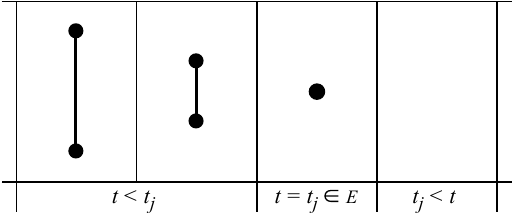}
        \subcaption{Deletion of a free edge}
        \label{fig:delFE}
    \end{minipage}
    \caption{Insertion or deletion of a free edge}
    \label{fig:IandDFE}
\end{figure}

\begin{figure}
    \begin{minipage}[b]{0.45\linewidth}
        \centering
        \includegraphics[width=1\linewidth]{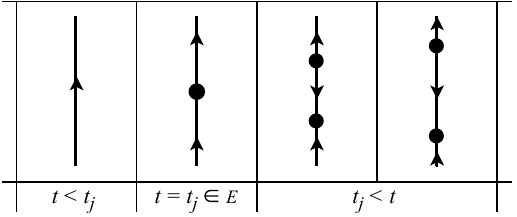}
        \subcaption{Insertion of a node pair}
        \label{fig:insDE}
    \end{minipage}
    \begin{minipage}[b]{0.45\linewidth}
        \centering
        \includegraphics[width=1\linewidth]{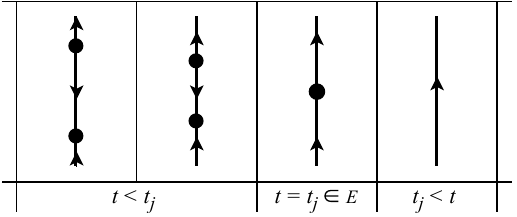}
        \subcaption{Deletion of a node pair}
        \label{fig:delDE}
    \end{minipage}
    \caption{Insertion or deletion of a node pair}
    \label{fig:IandDDE}
\end{figure}

\begin{defi}\label{2.13}
A \emph{singular curtain} of degree $d$ in $B^3$ is a $2$-dimensional simplicial complex $C\subset B^3$ satisfying the following conditions:
\begin{enumerate}
\item $C\cap\partial B^3=\emptyset$.
\item Each face is labeled by an element of $\{1,\dots,d-1\}$ and oriented.
\item After a small perturbation of $C$, its motion picture $\{C_t\}_{t\in[0,1]}$ satisfies the following:
\begin{enumerate}
\item Except for finitely many values $t\in[0,1]$, $C_t$ is a chart of degree $d$, and the values are denoted by $t_1,\dots,t_k$. 
\item Set $t_0=0$ and $t_{k+1}=1$. 
Then, on each interval $(t_i,t_{i+1})$, $C_t$ varies by an ambient isotopy of $B^2$ rel $\partial B^2$.
\item At each exceptional value $t_i$, one of the following occurs: a chart move, an insertion or deletion of a free edge (Figure \ref{fig:IandDFE}), or an insertion or deletion of a node pair (Figure \ref{fig:IandDDE}).
\end{enumerate}
\end{enumerate}
\end{defi}

Given a curtain $C$ with motion picture $\{C_t\}_{t\in[0,1]}$, we first define
$\partial^{\mathrm{int}}(C_t)$ and $\partial^{\mathrm{int}}(C)$ as follows.
Let $E=\{t_1,\dots,t_k\}\subset[0,1]$ be the set of exceptional values of $C$.
For $t\in[0,1]\setminus E$, the set $\partial^{\mathrm{int}}(C_t)$
consists of all black vertices and nodes of $C_t$.
For $t=t_i\in E$, the set $\partial^{\mathrm{int}}(C_t)$ consists of the points associated with the free edges and node pairs, as illustrated in the pictures at $t=t_i$ in \Cref{fig:IandDFE} and \Cref{fig:IandDDE}.
Then, we define
$$
\partial^{\mathrm{int}}(C)
=\bigcup_{t\in[0,1]}\partial^{\mathrm{int}}(C_t),
$$
which we call the \emph{internal boundary} of $C$.
In what follows, we write
$$
S(C)=\partial^{\mathrm{int}}(C).
$$

We next define $\partial^{\mathrm{ext}}(C_t)$ and $\partial^{\mathrm{ext}}(C)$.
Let $\partial^{\mathrm{ext}}(C_t)$ be the set of external boundary vertices of $C_t$.
We then define
$$
\partial^{\mathrm{ext}}(C)
=\bigcup_{t\in[0,1]}\partial^{\mathrm{ext}}(C_t)
$$
and call it the \emph{external boundary} of $C$.

\begin{figure}[htbp]
    \centering
    \begin{subfigure}[b]{0.25\linewidth}
        \centering
        \includegraphics[width=\linewidth]{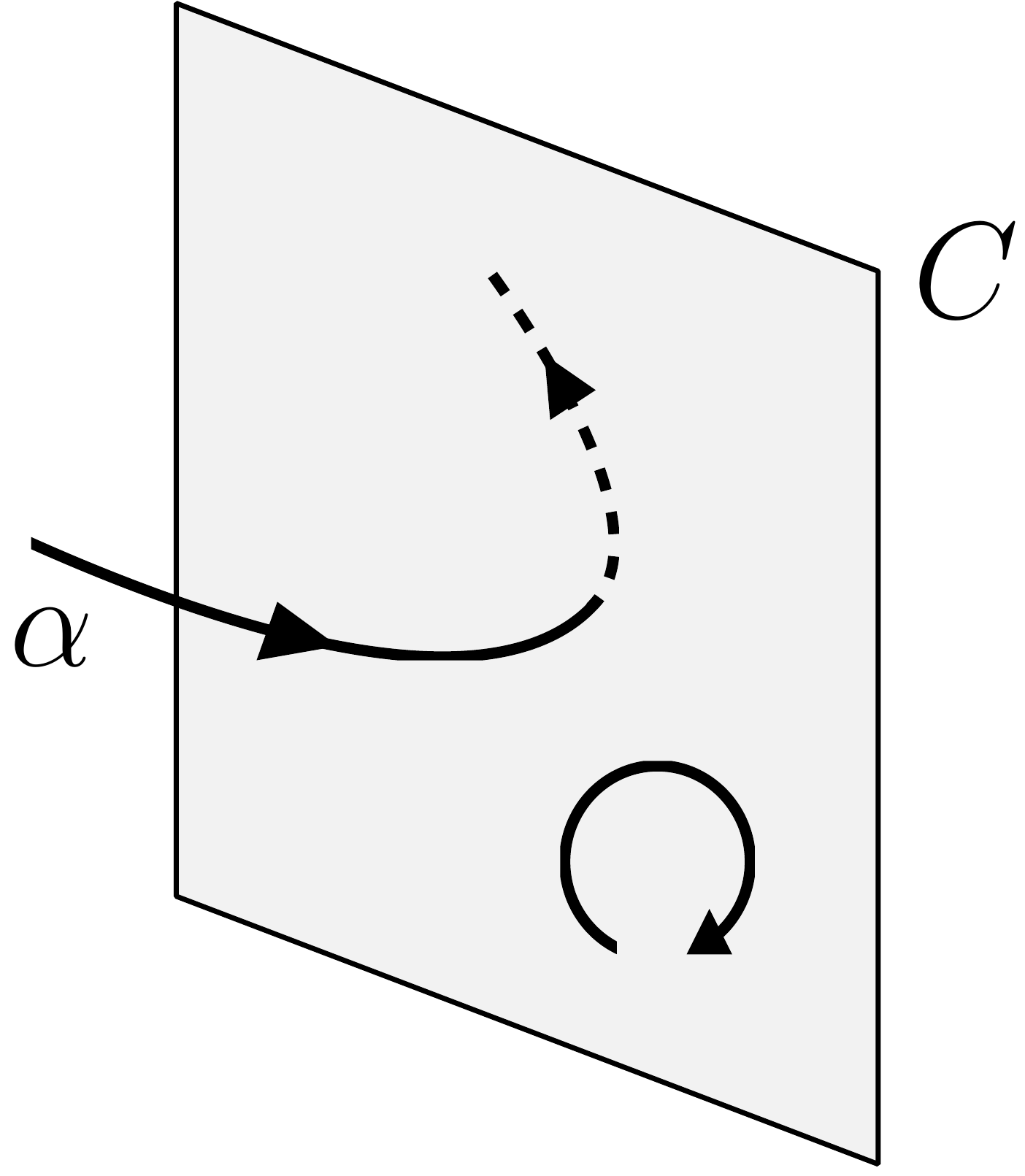}
        \caption{The case $\epsilon_k=+1$.}
        \label{fig:sign-plus}
    \end{subfigure}
    \hspace{40pt}
    \begin{subfigure}[b]{0.25\linewidth}
        \centering
        \includegraphics[width=\linewidth]{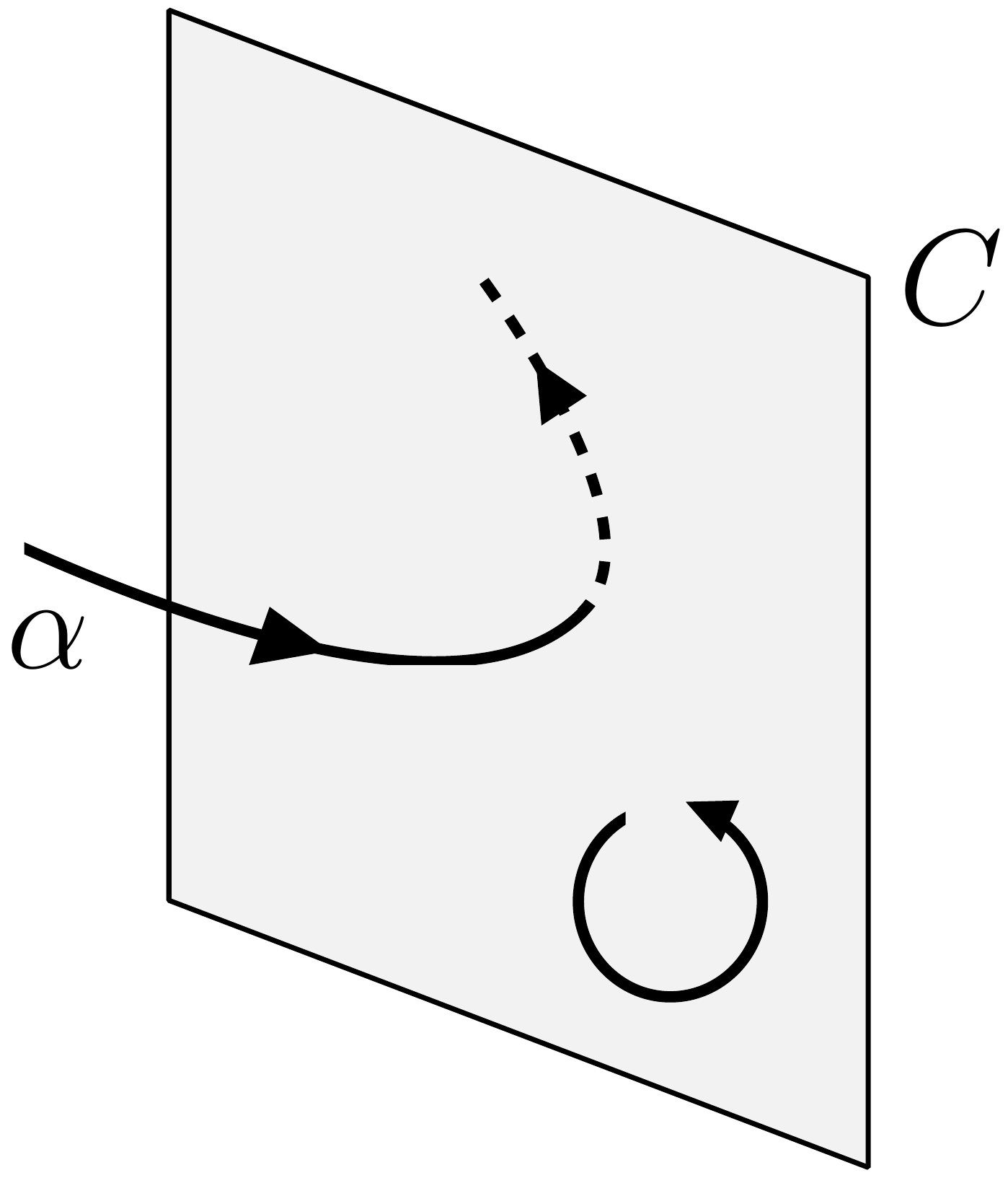}
        \caption{The case $\epsilon_k=-1$.}
        \label{fig:sign-minus}
    \end{subfigure}
    \caption{A neighborhood of an intersection point. The arrow on $\alpha$ indicates the direction of $\alpha$, while the oriented arrow on $C$ indicates the orientation of the corresponding face of $C$.
 }
    \label{fig:intersection-sign}
\end{figure}

To define the braid monodromy of $C$, we next introduce the intersection word. 
Fix a base point $q_0\in\partial B^3$, and consider a loop
$$
\alpha\colon([0,1],\{0,1\})\to(B^3\setminus S(C),q_0).
$$
After a small perturbation by homotopy, we may assume that $\alpha$ is in general position.
Then $\alpha$ intersects $C$ finitely many times. 
To the $k$-th intersection point, we assign $i_k\in\{1,\dots,d-1\}$ and $\epsilon_k\in\{+1,-1\}$ as follows. 
Here, $i_k$ is the label of the face containing the intersection point. 
Moreover, $\epsilon_k$ is defined to be $+1$ if the orientation of the face is clockwise when viewed in the direction of $\alpha$, and $-1$ if it is counterclockwise (see \Cref{fig:intersection-sign}).
We then obtain an element of $B_d$ by taking the product of
$
\sigma_{i_k}^{\epsilon_k}
$
in the order of the intersection points. 
This element is called the \emph{intersection word} associated with $[\alpha]$. 
Thus, we obtain the following definition.

\begin{defi}
Define a homomorphism
$$
\rho_C\colon \pi_1(B^3\setminus S(C),q_0)\to B_d
$$
by assigning to each $[\alpha]$ the intersection word defined above. 
This homomorphism is called the \emph{braid monodromy} of $C$.
\end{defi}

\begin{rem}
In this subsection, we consider only singular $3$-dimensional braids
over $B^3$ and the associated notions.
Singular $3$-dimensional braids over $S^3$ and the associated notions can be defined analogously once a base point in $S^3$ is fixed.
\end{rem}

\section{Proofs of the main theorems and construction of singular curtains}

In this section, we prove the main theorems of this paper and illustrate the method to construct a singular 3-dimensional braid from a singular curtain.

\subsection{From a singular $3$-dimensional braid to a singular curtain}
We first prove Theorems \ref{mainthm: monodromy->curtain} and \ref{mainthm: 3d.braid->curtain}.
The proof of Theorem \ref{mainthm: monodromy->curtain} proceeds by explicitly constructing a singular curtain.
To do this, we first identify $B^3$ and $L$ in a form that is easier to describe.
We identify $B^3$ with the rectangular solid $[-1,1] \times [0,1] \times [-2,2]$.
Let $B^2 = [-1,1] \times [0,1]$, and let $B_-$ and $B_+$ denote the left half $[-1,0] \times [0,1]$ and the right half $[0,1] \times [0,1]$ of $B^2$, respectively.
In this rectangular solid, we take a base point of $B^3$ at $q_0 = (0,1,1/2)$ and a base point of $B^2$ at $q_0^* = (0,1)$.

As a preparation for the proof, we assign names to several points and line segments in $B^2$ as follows.
Let $q_i^-$ (resp. $q_i^+$) denote the point $(-1/2, q_i) \in B_-$ (resp. $(1/2, q_i) \in B_+$), where $0 < q_1 < q_2 < \dots < q_d < 1$ are real numbers, and $A_i \subset B^2$ be the line segment connecting $q_i^-$ and $q_i^+$.

\begin{figure}
    \centering
    \includegraphics[width=0.5\linewidth]{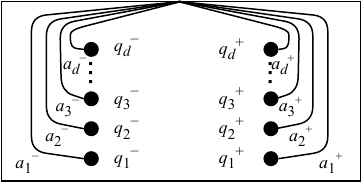}
    \caption{Hurwitz arc system }
    \label{fig:hurwitz}
\end{figure}

We also modify $L$ in $B^3$.
Applying the Alexander braid theorem, see \cite{KT} for example, we deform $L$ into the form of a closed braid.
Then, after an ambient isotopy of $B^3$, we assume that $L$ is of the following form:
\begin{itemize}
    \item $L \cap (B^2 \times \{t\}) = \varnothing \quad (|t|>1)$
    \item $L \cap (B^2 \times \{t\}) = \bigcup_{i = 1}^d A_i \times \{t\} \quad (|t|=1)$
    \item $L \cap (B^2 \times \{t\}) = \bigcup_{i = 1}^d \{q_i^-, q_i^+\} \times \{t\} \quad (-1 \le t \le 0 \text{ or } 1/2 \le t \le 1)$
    \item $L \cap (B_- \times [0,1/2])$ is a trivial braid $\{q_1^-, \dots, q_d^-\} \times [0,1/2]$
    \item $L \cap (B_+ \times [0,1/2])$ is a braid
\end{itemize}
It is therefore sufficient to construct a singular curtain $C$ for $L$ in this rectangular form.
Let $\{L_t\}_{t \in [-2,2]}$ denote the motion picture of $L \subset B^2 \times [-2,2]$.
Then
\[
L_{1/2} = \bigcup_{i = 1}^d \{q_i^-, q_i^+\},
\]
and hence $\pi_1(B^2 \setminus L_{1/2}, q_0^*)$ is generated by the meridian elements.
Now consider a Hurwitz arc system $(a_1^-, \dots, a_d^-, a_1^+, \dots, a_d^+)$ for $L_{1/2}$, as in Figure \ref{fig:hurwitz} and let $(x_1, \dots, x_d, y_1, \dots, y_d)$ be the corresponding generators of $\pi_1(B^2 \setminus L_{1/2}, q_0^*)$.

\begin{figure}
    \begin{minipage}[b]{0.45\linewidth}
        \centering
        \includegraphics[width=0.8\linewidth]{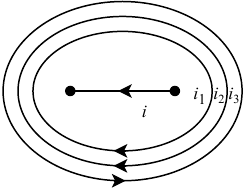}
        \subcaption{Example of an oval nest}
        \label{fig:ovns}
    \end{minipage}
    \begin{minipage}[b]{0.45\linewidth}
        \centering
        \includegraphics[width=0.8\linewidth]{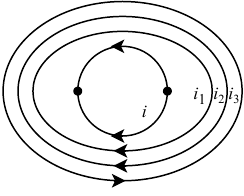}
        \subcaption{Example of a circular nest}
        \label{fig:cines}
    \end{minipage}
    \caption{A circular nest and a oval nest}
    \label{fig:nests}
\end{figure}

Moreover, let
\[
\iota : \pi_1(B^2 \setminus L_{1/2}, q_0^*) \to \pi_1(B^3 \setminus L, q_0)
\]
be the homomorphism induced by the inclusion
\[
(B^2 \times \{1/2\},\, L_{1/2} \times \{1/2\}) \hookrightarrow (B^3, L).
\]
Since $L \cap (B^2 \times [1/2,2])$ is a trivial $n$-tangle, we have $\iota(x_i) = \iota(y_i)^{-1}$.
Furthermore, by the assumption on $\rho$, if $(q_i^-,1/2) \in L^j$, then $\rho \circ \iota(x_i)$ is a conjugate of $\sigma_k^j$ or $\sigma_k^{-j}$ $(j=1,2)$.
Therefore, by the argument in Section 2.1, there exists a chart $\Gamma \subset B^2$ such that $S(\Gamma) = L_{1/2}$ and $\rho_\Gamma = \rho \circ \iota$.
Moreover, we may assume that $\Gamma$ is a disjoint union $\coprod_{i=1}^d U_i$ of oval or circular nests such that the free edge or one edge of the node pair of $U_i$ is $A_i$.
Here, an oval nest is a subgraph consisting of one free edge and surrounding hoops, and a circular nest is a subgraph consisting of a hoop with a pair of nodes and surrounding hoops (See Figure \ref{fig:nests}).

We now construct a desired curtain $C$ from this chart.
Let $\{C_t\}$ be the motion picture of $C$.

\vspace{5pt}
\noindent
\rm{Step 1 ($1/2 \le |t| \le 2$)}
\hspace{3pt}
In this step, we construct the outer part of the curtain, namely the portion corresponding to the levels away from the middle slice $t=0$.
For $1/2 \le |t| \le 1$, we first keep the chart structure constant in the $t$-direction by defining
\[
C_t = \bigcup_{i=1}^d U_i \times \{t\}.
\]

Next, we modify each nest so that the singular curtain can be capped off near $|t|=2$.
Given a circular nest $U_i \supset A_i$, we obtain a graph $V_i$ from $U_i$ by reversing the orientation of the edge in $A_i$ and deleting the nodes at the endpoints of $A_i$, thus replacing the central node pair with a hoop.
On the other hand, given an oval nest $U_i \supset A_i$, we define $V_i$ to be the subgraph $U_i \setminus A_i$.
Using these graphs $V_i$, we define
\[
C_t = \coprod_{i=1}^d V_i \times \{t\}
\]
for $1 < |t| \le 3/2$.
Since $C_{3/2}$ consists only of hoops, the remaining part can be filled in by disks in $B^2 \times [3/2, 2]$.
Thus, we define
\[
C \cap (B^2 \times [3/2,2])
\]
to be a disjoint union $D = \coprod_k D_k$ of disks properly embedded in $B^2 \times [3/2,2]$ such that
\[
\partial D = C_{3/2}.
\]

Similarly, we construct $C \cap (B^2 \times [-2, -3/2])$.

\vspace{5pt}
\noindent
\rm{Step 2 ($0 \le t \le 1/2$)}
\hspace{3pt}
In this step, we construct the part of the singular curtain between the middle level $t=0$ and the chart at $t=1/2$ by following the motion of the link $L_t$.
From the definition of $L$ in the rectangular solid, there exists an ambient isotopy
$\{\phi_t : B^2 \to B^2\}_{0 \le t \le 1/2}$ satisfying
\begin{itemize}
    \item $\phi_t|_{B_- \cup \partial B_+} = \mathrm{id}_{B_- \cup \partial B_+} \quad (t \in [0,1/2])$,
    \item $\phi_{1/2} = \mathrm{id}_{B^2}$, and
    \item $L_t = \phi_t(\{q_1^-,\dots,q_d^-, q_1^+,\dots,q_d^+\})$.
\end{itemize}
We define
\[
C_t = \phi_t(C_{1/2})
\]
for $0 \le t \le 1/2$.

\vspace{5pt}
\noindent
\rm{Step 3 ($-1/2 \le t \le 0$)}
\hspace{3pt}
In the final step, we connect the chart at $t=0$ with that at $t=-1/2$ by using chart moves.
Let $\rho_t$ denote the braid monodromy of the chart $C_t$.
By the above construction of $C$, we have $\rho_{-1/2} = \rho_0$.
Thus, there exists a finite sequence
\begin{equation}
C_0 = \Gamma_0 \to \Gamma_1 \to \cdots \to \Gamma_l = C_{-1/2}
\label{eq:cnst_curtain_from_cmove}
\end{equation}
consisting of ambient isotopies of $B^2$ and singular chart moves fixing $S(C_0)=L_0$.
We define $C \cap (B^2 \times [-1/2,0])$ to be the singular curtain induced by this sequence \eqref{eq:cnst_curtain_from_cmove}.
This completes the proof of Theorem \ref{mainthm: monodromy->curtain}.

For any singular $3$-dimensional braid $M$, the monodromy $\rho_M$ is a homomorphism from $\pi_1(B^3 \setminus S(M), q_0)$ to $B_d$.
Therefore, by taking $\rho = \rho_M$ in Theorem \ref{mainthm: monodromy->curtain}, we obtain a curtain $C$ satisfying $S(C) = L = S(M)$ and $\rho_C = \rho_M$.
Therefore, Theorem~\ref{mainthm: 3d.braid->curtain} follows.

\subsection{From a singular curtain to a singular $3$-dimensional braid}

In the previous subsection, we explained how to obtain a singular curtain from a given singular $3$-dimensional braid.
In this subsection, we conversely present how to construct a singular $3$-dimensional braid from a given singular curtain.

Let $C \subset B^3 = B^2 \times [0,1]$ be a singular curtain of degree $d$, and let $\{C_t\}_{t\in[0,1]}$ be its motion picture.
After a small perturbation of $C$, we may assume that $C$ satisfies conditions (1), (2), and (a)--(c) of (3) in \Cref{2.13}.
Let $E=\{t_1,\dots,t_k\}$ denote the set of exceptional values.
First, by the definition of a singular curtain, the change of $C_t$ is given by ambient isotopy for $t \in [0,1]\setminus E$.
Hence, on each connected component of $[0,1]\setminus E$, we obtain a family of equivalent singular $2$-dimensional braids.
Next, at each exceptional value, chart moves, edge insertions, and edge deletions occur.
An insertion or deletion of a free edge corresponds to a $1$-handle surgery or its inverse, respectively.
An insertion or deletion of a node pair corresponds to the creation of a pair of double points on the surface or to the cancellation of such a pair, respectively.
Therefore, these correspondences naturally determine the singular $3$-dimensional braid associated with the given singular curtain.

\section*{Aknowledgement}
The first author is supported by WISE program (MEXT) at Kyushu University and JSPS KAKENHI Grant number JP26KJ1778.
The second author is supported by JST SPRING, Grant Number JPMJSP2138.
The authors would like to thank Seiichi Kamada for carefully reading the first draft of this paper, pointing out several issues

\section*{AI Declaration}
We used ChatGPT (OpenAI) to check for typesetting and grammatical errors.
We take full responsibility for the content of this paper.

\end{document}